%% file: main.tex
\documentclass{article}
\usepackage{arxiv}

\usepackage[T1]{fontenc}
\usepackage{microtype}

\usepackage{graphicx}
\usepackage{xcolor}
\usepackage{tikz}

\usepackage{amsmath,amssymb,amsthm,enumitem,mathtools}

\usepackage{booktabs}

\definecolor{linkblue}{HTML}{1F4E9A}
\usepackage[colorlinks=true,linkcolor=linkblue,citecolor=linkblue,urlcolor=linkblue]{hyperref}
\usepackage{orcidlink}
\hypersetup{pdftitle={Single Bids and Bid Curves in Sequential Electricity Auctions: A Convex Hull Result}, pdfauthor={Ambrogio Maria Bernardelli, Stefano Gualandi}}

\input{definitions.tex}

\newcommand{\da}{\mathrm{da}}
\newcommand{\Nset}{\mathcal{N}}
\newcommand{\Dset}{\mathcal{D}}
\newcommand{\Lset}{\mathcal{L}}
\newcommand{\Cset}{\mathcal{C}}
\newcommand{\Aset}{\mathcal{A}}
\newcommand{\Vset}{\mathcal{V}}
\newcommand{\up}[1]{\ones_{>#1}}
\newcommand{\low}[1]{\ones_{\le #1}}

\newcommand{\mynote}[1]{}

\title{Single Bids and Bid Curves in Sequential Electricity Auctions: A Convex Hull Result}
\author{%
	Ambrogio Maria Bernardelli\,\orcidlink{0000-0002-2328-7062}\thanks{%
		\raggedright Department of Mathematics ``F. Casorati'', University of Pavia, 27100 Pavia, Italy.\newline
		\texttt{ambrogiomaria.bernardelli@unipv.it}, \texttt{stefano.gualandi@unipv.it}}
	\quad Stefano Gualandi\,\orcidlink{0000-0002-2111-3528}\footnotemark[1]}
\date{}
\renewcommand{\shorttitle}{Single Bids and Bid Curves in Sequential Electricity Auctions}
\begin{document}
\maketitle

\begin{abstract}
	A producer adjusts its day-ahead position in a sequence of intraday auctions on a scenario tree, with a single imbalance price.
	At each decision node, it submits one price-quantity bid, which is accepted in full or rejected, a rule usually modeled with big-M constraints.
	We show that, at each node, the convex hull of the offered quantity and the accepted quantities in the $K$ child scenarios is described by $K+3$ inequalities, and that its projection is the set of outcomes of bid curves with bounded total volume.
	Hence, the relaxation obtained from these hulls is the problem with bid curves: it is exact, with a closed-form optimal value for a risk-neutral producer, and its gap under a conditional value-at-risk term is the value of bid curves over single bids.
	From the hull's $2K+2$ vertices, we also obtain a disjunctive formulation without big-M constants whose linear relaxation recovers this polytope.
	On Italian instances with 96 quarter-hours traded together and each bid capped at $10\%$ of its quarter-hour's day-ahead position, bid curves add less than $0.02\%$ of the gain from intraday trading.
	The disjunctive formulation solves every such instance in at most 3.1 seconds of solver time, while big-M reaches the ten-minute limit on over half of the larger risk-averse instances.
\end{abstract}


%==========================================================================
\section{Introduction}
\label{sec:introduction}
%==========================================================================

In European electricity markets, energy is traded in a day-ahead auction and then in intraday sessions, and deviations from the final position are settled at an imbalance price.
In Italy, continuous intraday trading is interleaved with three auctions, MI-A1, MI-A2, and MI-A3: the first two cover the whole delivery day and MI-A3 its second half~\cite[p.~26]{gmevademecum}.
Imbalances are settled at a single price for both directions~\cite{arera523,arera227}.
A producer with uncertain output, such as a wind or solar plant, uses these auctions to correct its position as forecasts improve.

Multistage stochastic programming over a scenario tree is the standard tool for this problem~\cite{birge2011introduction,conejo2010decision}, with models for wind producers~\cite{carrion2025optimal,morales2010short,pousinho2011risk}, virtual power plants~\cite{silva2022multistage,wozabal2020optimal}, and producers in sequential markets~\cite{boomsma2014bidding,finnah2022optimal,kraft2023stochastic}.
These models maximize the expected profit~\cite{boomsma2014bidding,finnah2022optimal,silva2022multistage} or include the conditional value-at-risk (CVaR)~\cite{rockafellar2000optimization,rockafellar2002conditional} of the profit~\cite{carrion2025optimal,kraft2023stochastic,pousinho2011risk,wozabal2020optimal}.
With a \emph{bid curve}, the accepted quantity is a nondecreasing function of the clearing price; on finitely many scenarios this gives linear ordering constraints~\cite{boomsma2014bidding,fleten2005constructing,herding2023stochastic,morales2010short}, and restricting the bid prices to the scenario prices incurs no loss of optimality, so the curve problem is a linear program~\cite{mazzi2018price,mones2023general,wang2026battery}.
The Italian auctions accept curves, as series of price-quantity offers for the same portfolio and quarter-hour~\cite[pp.~20, 27]{gmevademecum}.
With a \emph{single bid}, a price-quantity pair is accepted in full or rejected; this rule is written with binary variables and big-M constraints~\cite{krishnamurthy2018energy,kwon2026stochastic}, or by limiting the number of points of a curve with binary variables~\cite{herding2023stochastic}.
For a risk-neutral producer with a bounded net position, Finnah~\cite{finnah2022optimal} shows that, under a single-crossing condition, an optimal bidding function jumps at a price threshold from the lowest to the highest allowed quantity, and two bids implement it.
On scenario trees, convex hulls at a node with its children are known for the self-scheduling unit commitment of a price taker, which chooses only quantities~\cite{pan2016strong,pan2022integrated}.
We are not aware of a description of the convex hull of single price-quantity bids, nor of the fact that their relaxation is the bid-curve problem.

Preliminary tests in the master's thesis of Stimolo~\cite{stimolo2026thesis} replaced the big-M constraints with disjunctive cuts~\cite{balas1985disjunctive,balas1998disjunctive,fischetti2011separation} and observed that a few inequalities, which we proposed from the cuts, closed most of the gap; this paper explains why, with the following contributions.
\begin{enumerate}[label=(\roman*),leftmargin=*]
	\item At one node with $K$ children, the convex hull of single bids has $K + 3$ facets and $2K + 2$ vertices (Theorem~\ref{thm:hull}).
	Two facets link the offered quantity to the accepted quantities at the lowest and highest prices.
	Together with the price ordering, they imply all the linking inequalities tested in~\cite{stimolo2026thesis}.
	\item Its projection is the set of outcomes of bid curves whose total volume, the sum of the sell and buy quantities, is at most the bound on a single bid (Proposition~\ref{prop:curves}).
	\item When no constraint couples the nodes, the hull relaxation is exact for a risk-neutral producer, in closed form; with a CVaR term, its gap equals the value of bid curves, which can be large (Theorem~\ref{thm:multistage}, Example~\ref{ex:marketmaker}).
	\item The standard disjunctive formulation, whose relaxation is the hull (Proposition~\ref{prop:sharp}), solves daily Italian instances, with 96 quarter-hours coupled by the CVaR, in seconds, while big-M and indicator formulations are much slower (\Sec\ref{sec:experiments}).
\end{enumerate}

The rest of the paper is organized as follows.
\Sec\ref{sec:problem} states the bidding problem on a scenario tree.
\Sec\ref{sec:hull} describes the convex hull of single bids at one node and its projection onto the accepted quantities.
\Sec\ref{sec:multistage} derives the consequences for the multistage problem, and \Sec\ref{sec:formulations} the formulations of the single-bid rule that we compare.
\Sec\ref{sec:experiments} reports experiments on Italian data, and Appendix~\ref{app:formulations} writes out the price-based formulations used for comparison.

%==========================================================================
\section{The Bidding Problem}
\label{sec:problem}
%==========================================================================

We consider one delivery period, in which the producer holds a day-ahead position $q^\da > 0$ sold at the price $\pi^\da$, takes part in $R$ intraday auctions, and settles the difference between production and final position at the imbalance price.

\paragraph{Scenario tree.}
Uncertainty is described by a rooted tree with node set $\Nset$, root $0$, stages $t(n)$ with $t(0) = 0$, children $\Cset(n)$, and unconditional probabilities $\phi_n > 0$ with $\phi_0 = 1$ and $\phi_n = \sum_{m \in \Cset(n)} \phi_m$ for every node $n$ that is not a leaf.
A node $m$ with $1 \le t(m) \le R$ is an outcome of auction $t(m)$ with clearing price $\pi_m$.
A leaf $\ell \in \Lset$ has stage $R + 1$, production $g_\ell$, and imbalance price $\lambda_\ell$; $\Aset(\ell)$ denotes its ancestors other than the root.

\paragraph{Bids and acceptance.}
At a decision node $n \in \Dset$, \ie, a node with stage $t(n) \le R - 1$, the producer submits to auction $t(n) + 1$ a bid $(q_n, p_n)$ with $|q_n| \le u_n$, where $u_n > 0$ is a given bound; $q_n > 0$ offers to sell and $q_n < 0$ offers to buy.
The producer is a price taker, and the bid is accepted in full or rejected: the accepted quantity in a child $m \in \Cset(n)$ is
\begin{equation}
	\label{eq:acceptance}
	\gamma_m =
	\begin{cases}
		q_n & \text{if } q_n > 0 \text{ and } p_n \le \pi_m, \text{ or } q_n < 0 \text{ and } p_n \ge \pi_m,\\
		0 & \text{otherwise}.
	\end{cases}
\end{equation}
We denote by $A_n$ the set of vectors $(q_n, p_n, (\gamma_m)_{m \in \Cset(n)})$ that satisfy $|q_n| \le u_n$ and~\eqref{eq:acceptance}.

\paragraph{Profit and objective.}
Quantities are energy volumes over the delivery period, and with a single imbalance price the profit in leaf $\ell$ is
\begin{equation*}
	f_\ell = \pi^\da q^\da + \sum_{m \in \Aset(\ell)} \pi_m \gamma_m + \lambda_\ell \Bigl( g_\ell - q^\da - \sum_{m \in \Aset(\ell)} \gamma_m \Bigr).
\end{equation*}
The producer maximizes a combination of the expected profit and the CVaR of the loss at level $\beta \in [0, 1)$, with weight $\eta \in [0, 1]$.
With the representation of~\cite{rockafellar2000optimization}, the \emph{single-bid problem} is
\begin{equation}
	\label{eq:P}
	\begin{array}{ll}
		\text{maximize} & (1 - \eta) \sum_{\ell \in \Lset} \phi_\ell f_\ell - \eta \bigl( \tau + \sum_{\ell \in \Lset} \phi_\ell s_\ell / (1 - \beta) \bigr)\\
		\text{subject to} & s_\ell \ge -f_\ell - \tau, \quad s_\ell \ge 0, \quad \ell \in \Lset,\\
		& (q_n, p_n, (\gamma_m)_{m \in \Cset(n)}) \in A_n, \quad n \in \Dset,
	\end{array}
\end{equation}
with variables $q_n$, $p_n$, $\gamma_m$, $s_\ell$, and $\tau$.
The tree gives nonanticipativity, and $A_n$ is nonconvex.

\paragraph{Several periods.}
For several delivery periods $j$ traded in the same auctions, such as the quarter-hours of a day, nodes carry prices $\pi_{mj}$, $\lambda_{\ell j}$ and productions $g_{\ell j}$ per period.
A decision node submits one bid $(q_{nj}, p_{nj})$ with $|q_{nj}| \le u_{nj}$ per period, accepted with the prices of that period, and the CVaR is taken on the total profit.
The results below apply to each pair $(n, j)$, with the children sorted by their prices in period $j$ and sums over the pairs.

%==========================================================================
\section{The Convex Hull at One Node}
\label{sec:hull}
%==========================================================================

Fix a decision node, drop the index $n$, and sort its children $i = 1, \ldots, K$ by price.

\begin{assumption}
	\label{ass:distinct}
	The clearing prices of the children are distinct, $\pi_1 < \pi_2 < \cdots < \pi_K$.
\end{assumption}

Children with equal prices get the same accepted quantity under~\eqref{eq:acceptance}; with this equality as a constraint, everything below applies to the distinct prices.
The bid price enters only through~\eqref{eq:acceptance}, so we study the set $S \subseteq \reals \times \reals^K$ of pairs $(q, \gamma)$ such that $(q, p, \gamma) \in A$ for some $p$.
For $k = 0, \ldots, K$, let $\up{k} \in \reals^K$ have ones in positions $k + 1, \ldots, K$ and zeros elsewhere, and $\low{k} = \ones - \up{k}$.

\begin{lemma}
	\label{lem:segments}
	Under Assumption~\ref{ass:distinct}, the set $S$ is the union of the $2K + 2$ segments $\{ (q, q \up{k}) \mid 0 \le q \le u \}$ and $\{ (q, q \low{k}) \mid -u \le q \le 0 \}$, $k = 0, \ldots, K$.
\end{lemma}

\begin{proof}
	A sell bid, $q > 0$, is accepted exactly in the children with $\pi_i \ge p$, which are $k + 1, \ldots, K$ for some $k$, so $\gamma = q \up{k}$; the price $p \le \pi_1$ gives $k = 0$, $p \in (\pi_k, \pi_{k+1}]$ gives $k$ for $1 \le k \le K - 1$, and $p > \pi_K$ gives $k = K$.
	A buy bid, $q < 0$, is accepted exactly in the children with $\pi_i \le p$, which are $1, \ldots, k$ for some $k$, so $\gamma = q \low{k}$, and every $k$ is obtained in the same way; $q = 0$ gives $\gamma = 0$.
\end{proof}

Each segment joins the origin to a point of $\Vset = \{ (u, u \up{k}) \} \cup \{ (-u, -u \low{k}) \}$, $k = 0, \ldots, K$, and the origin is the midpoint of $(u, u \up{K}) = (u, 0)$ and $(-u, -u \low{0}) = (-u, 0)$, so $\conv S = \conv \Vset$.

\begin{theorem}
	\label{thm:hull}
	Under Assumption~\ref{ass:distinct}, the convex hull of $S$ is
	\begin{equation*}
		T = \{ (q, \gamma) \in \reals \times \reals^K \mid -u \le q \le u, \ \gamma_1 \le \gamma_2 \le \cdots \le \gamma_K, \ 2 \gamma_K - u \le q \le 2 \gamma_1 + u \},
	\end{equation*}
	and its vertices are the $2K + 2$ points of $\Vset$.
\end{theorem}

\begin{proof}
	The affine map $t = (q + u)/(2u)$, $z = \gamma/u + (1 - t) \ones$ is invertible, with inverse $q = u(2t - 1)$, $\gamma = u (z - (1 - t) \ones)$.
	It maps the bounds on $q$ to $0 \le t \le 1$ and the ordering of $\gamma$ to the ordering of $z$, and, since $2 \gamma_K - u - q = 2u (z_K - 1)$ and $2 \gamma_1 + u - q = 2u z_1$, the linking inequalities to $z_K \le 1$ and $z_1 \ge 0$.
	So $T$ is the image of $[0, 1] \times \Delta$, where $\Delta = \{ z \in \reals^K \mid 0 \le z_1 \le \cdots \le z_K \le 1 \}$.
	Each $z \in \Delta$ is the convex combination $z_1 \up{0} + \sum_{j=1}^{K-1} (z_{j+1} - z_j) \up{j} + (1 - z_K) \up{K}$ of the points $\up{0}, \ldots, \up{K}$, which lie in $\Delta$ and are affinely independent, so $\Delta$ is the simplex with these vertices.
	The vertices of $[0, 1] \times \Delta$ are the points $(1, \up{k})$ and $(0, \up{k})$, and the inverse map sends them to $(u, u \up{k})$ and $(-u, -u \low{k})$.
	Hence the vertices of $T$ are the $2K + 2$ points of $\Vset$, and $T = \conv \Vset = \conv S$.
\end{proof}

\begin{remark}
	\label{rem:facets}
	Since $T$ is affinely equivalent to the product of an interval and a $K$-dimensional simplex, it has dimension $K + 1$, and each of its $K + 3$ inequalities defines a facet.
	Indeed, the facets of a product of two polytopes are the products of a facet of one factor with the other factor; the interval $[0, 1]$ has the two facets given by the bounds on $q$, and $\Delta$ has the $K + 1$ facets $z_1 \ge 0$, $z_i \le z_{i+1}$ for $i = 1, \ldots, K - 1$, and $z_K \le 1$, given by the linking and ordering inequalities.
	So none of the inequalities of Theorem~\ref{thm:hull} can be dropped.
\end{remark}

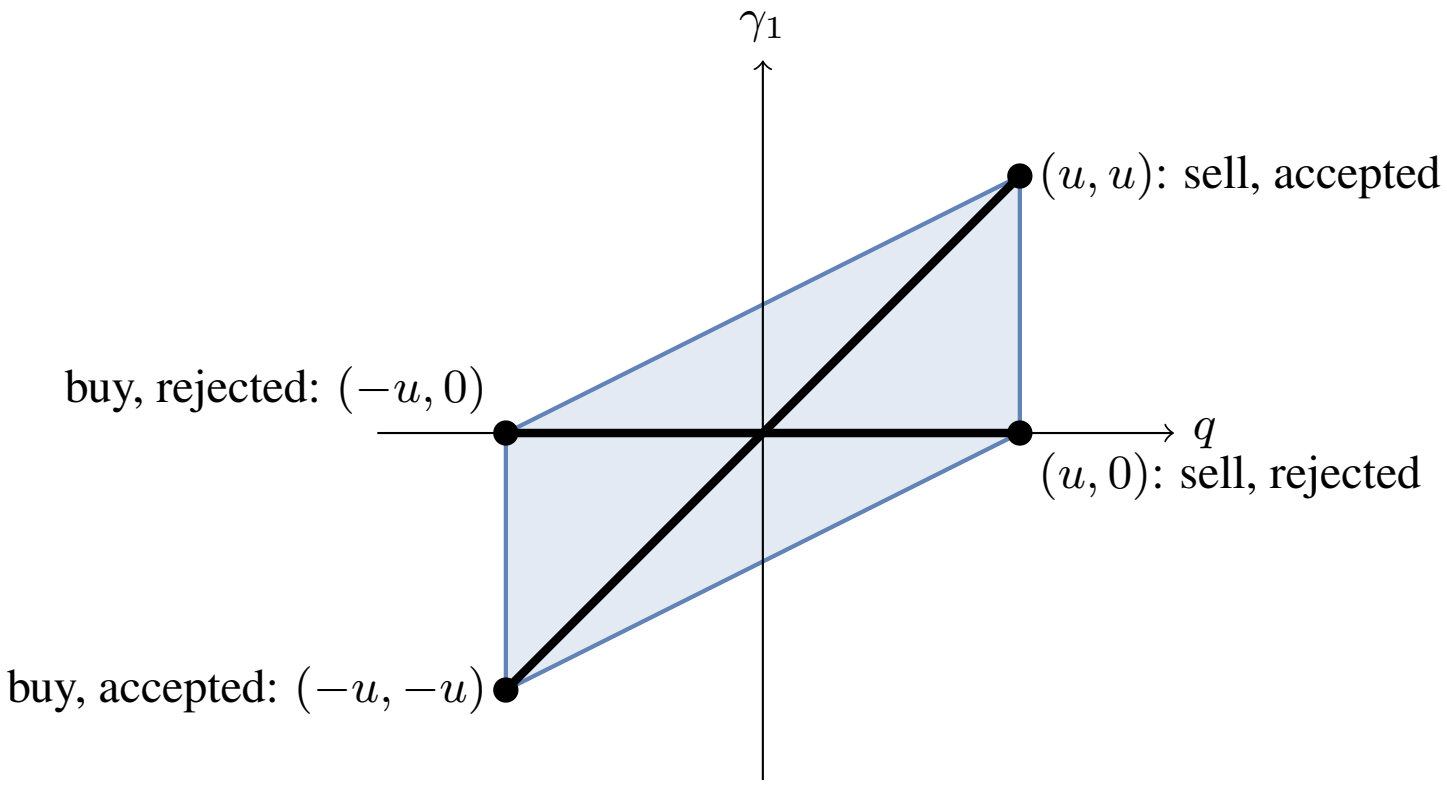
\begin{figure}[t]
	\centering
	\begin{tikzpicture}[scale=1.7, every node/.style={font=\small}]
		\fill[linkblue!12] (-1,-1) -- (1,0) -- (1,1) -- (-1,0) -- cycle;
		\draw[linkblue!70, thick] (-1,-1) -- (1,0) -- (1,1) -- (-1,0) -- cycle;
		\draw[->] (-1.5,0) -- (1.6,0) node[right] {$q$};
		\draw[->] (0,-1.35) -- (0,1.45) node[above] {$\gamma_1$};
		\draw[line width=1.6pt] (-1,-1) -- (1,1);
		\draw[line width=1.6pt] (-1,0) -- (1,0);
		\foreach \x/\y in {1/1, 1/0, -1/0, -1/-1} \fill (\x,\y) circle (1.4pt);
		\node[right] at (1,1) {$(u, u)$: sell, accepted};
		\node[below right] at (1,0) {$(u, 0)$: sell, rejected};
		\node[above left] at (-1,0) {buy, rejected: $(-u, 0)$};
		\node[left] at (-1,-1) {buy, accepted: $(-u, -u)$};
	\end{tikzpicture}
	\caption{Single bids at a node with one child ($K = 1$).
		The set $S$ (thick segments) contains the outcomes $\gamma_1 = q$ (accepted) and $\gamma_1 = 0$ (rejected) of sell bids, $q > 0$, and of buy bids, $q < 0$.
		Its convex hull $T$ (shaded) is the parallelogram $-u \le q \le u$, $2 \gamma_1 - u \le q \le 2 \gamma_1 + u$, whose vertices are the four points of $\Vset$.}
	\label{fig:hull}
\end{figure}

Figure~\ref{fig:hull} shows the case $K = 1$.
Given the ordering constraints, the linking inequalities are equivalent to $2 \gamma_i - u \le q \le 2 \gamma_i + u$ for $i = 1, \ldots, K$; in this form they are the inequalities tested in~\cite{stimolo2026thesis}.
With $\pi_0 = -\infty$ and $\pi_{K+1} = +\infty$, the vertex $(u, u \up{k})$ is a sell bid of size $u$ with any price in $(\pi_k, \pi_{k+1}]$, and $(-u, -u \low{k})$ is a buy bid of size $u$ with any price in $[\pi_k, \pi_{k+1})$ (intervals open at infinity).
A price in the interior of these intervals avoids ties with the clearing price, where real auctions may accept a bid partially~\cite[pp.~20, 23]{gmevademecum}.

\begin{corollary}
	\label{cor:projection}
	Under Assumption~\ref{ass:distinct}, the projection of $\conv S$ onto $\gamma$ is
	\begin{equation*}
		G = \{ \gamma \in \reals^K \mid \gamma_1 \le \cdots \le \gamma_K, \ \gamma_K - \gamma_1 \le u, \ \gamma_K \le u, \ \gamma_1 \ge -u \}.
	\end{equation*}
\end{corollary}

\begin{proof}
	By Theorem~\ref{thm:hull}, a nondecreasing $\gamma$ is in the projection if and only if some $q$ lies between $\max\{-u, 2\gamma_K - u\}$ and $\min\{u, 2\gamma_1 + u\}$.
\end{proof}

A \emph{bid curve} is a finite set of offers, each accepted in full or rejected by~\eqref{eq:acceptance}: sell offers $(s, a)$ sell $s \ge 0$ if the price is at least $a$, and buy offers $(b, c)$ buy $b \ge 0$ if the price is at most $c$.
Its outcome $\gamma(\pi)$ is the net accepted quantity at price $\pi$, a nondecreasing step function, and its \emph{volume} is the total quantity of its offers.

\begin{proposition}
	\label{prop:curves}
	Under Assumption~\ref{ass:distinct}, $\gamma \in G$ if and only if $\gamma = (\gamma(\pi_1), \ldots, \gamma(\pi_K))$ for a bid curve with volume at most $u$; curves with at most $K$ offers suffice.
\end{proposition}

\begin{proof}
	The outcome of a curve with volume at most $u$ is nondecreasing, and $\gamma(\pi_K)$, $-\gamma(\pi_1)$, and $\gamma(\pi_K) - \gamma(\pi_1)$ are at most the total sell quantity, the total buy quantity, and their sum, the volume; so it belongs to $G$.
	Conversely, for $\gamma \in G$ let $\gamma^+_i = \max\{\gamma_i, 0\}$ and $\gamma^-_i = \max\{-\gamma_i, 0\}$, and place at each price $\pi_i$ a sell offer of quantity $\gamma^+_i - \gamma^+_{i-1}$ and a buy offer of quantity $\gamma^-_i - \gamma^-_{i+1}$, with $\gamma^+_0 = \gamma^-_{K+1} = 0$; these quantities are nonnegative because $\gamma$ is nondecreasing.
	At $\pi_k$ the accepted offers are the sell offers with $i \le k$ and the buy offers with $i \ge k$, so the outcome is $\gamma^+_k - \gamma^-_k = \gamma_k$; a positive sell (buy) offer at $\pi_i$ requires $\gamma_i > 0$ ($\gamma_i < 0$), so at most $K$ offers are positive.
	The volume $\gamma^+_K + \gamma^-_1$ equals $\gamma_K - \gamma_1$, $\gamma_K$, or $-\gamma_1$ according to the signs of $\gamma_1$ and $\gamma_K$, and is at most $u$ in each case.
\end{proof}

It is known that $K$ offers at the scenario prices suffice~\cite{mazzi2018price,mones2023general,wang2026battery}.
What we add is that these outcomes are exactly the projection of the hull of single bids, with a bound on the total volume of sell and buy offers, which is stricter than a bound on the net accepted quantity.
The market does not impose this volume cap; we use it to measure the benefit of splitting a bid into several offers with the same total volume.

%==========================================================================
\section{Consequences for the Multistage Problem}
\label{sec:multistage}
%==========================================================================

Let Assumption~\ref{ass:distinct} hold at every decision node $n$, and let $S_n$, $T_n$, and $G_n$ be the sets of \Sec\ref{sec:hull} with bound $u_n$.
Dropping $p_n$ and replacing each constraint $(q_n, p_n, \gamma) \in A_n$ of~\eqref{eq:P} by $(q_n, \gamma) \in T_n$ gives a linear program~(\={P}), a relaxation of~\eqref{eq:P} since $S_n \subseteq T_n$.
In~\eqref{eq:P} the bounds $u_n$ are fixed and no constraint, such as a bound on the cumulative position, couples the nodes: only the CVaR does, and part (b) below relies on this.
For a child $m$ of a decision node let $\sigma_m = \phi_m (\pi_m - \Expect[\lambda \mid m])$, where $\Expect[\lambda \mid m]$ is the expected imbalance price given $m$.

\begin{theorem}
	\label{thm:multistage}
	(a) The optimal value of~(\={P}) equals the optimal value of the bid-curve problem, in which each decision node $n$ submits a curve with volume at most $u_n$, and it is an upper bound on the optimal value of~\eqref{eq:P}.
	(b) If $\eta = 0$, problems~\eqref{eq:P} and~(\={P}) have the same optimal value, equal to $\pi^\da q^\da + \sum_{\ell \in \Lset} \phi_\ell \lambda_\ell (g_\ell - q^\da)$ plus, for each decision node $n$ with children $m_1, \ldots, m_K$ sorted by price and $\sigma_i = \sigma_{m_i}$,
	\begin{equation}
		\label{eq:closedform}
		u_n \max \Bigl\{ \max_{0 \le k \le K} \sum_{i > k} \sigma_i, \ \max_{0 \le k \le K} \Bigl( - \sum_{i \le k} \sigma_i \Bigr) \Bigr\}.
	\end{equation}
\end{theorem}

\begin{proof}
	(a) The profits, and hence the objective and the CVaR constraints, depend on the accepted quantities but not on $q_n$, which appears only in $(q_n, \gamma) \in T_n$.
	Projecting $q_n$ out replaces this constraint by $\gamma \in G_n$ (Corollary~\ref{cor:projection}), the set of outcomes of curves with volume at most $u_n$ (Proposition~\ref{prop:curves}).
	(b) For $\eta = 0$ the variables $s_\ell$ and $\tau$ do not affect the objective; substituting $f_\ell$ and exchanging the sums over leaves and ancestors gives the objective $\pi^\da q^\da + \sum_\ell \phi_\ell \lambda_\ell (g_\ell - q^\da) + \sum_m \sigma_m \gamma_m$.
	This linear function is maximized over the product of the polytopes $T_n$, so the problem splits into one linear program per decision node, which maximizes $\sum_i \sigma_i \gamma_{m_i}$ over $T_n$.
	Each of these has an optimal vertex, which by Theorem~\ref{thm:hull} is a single bid in $\Vset_n \subseteq S_n$, so the relaxation has an optimal solution feasible for~\eqref{eq:P}.
	The values of $\sum_i \sigma_i \gamma_{m_i}$ at $(u_n, u_n \up{k})$ and $(-u_n, -u_n \low{k})$ give~\eqref{eq:closedform}.
\end{proof}

A risk-neutral producer compares, in each child, the auction price with the expected imbalance price conditional on that child; it sells $u_n$ in the children above a price threshold, or buys $u_n$ in the children below one, whichever gives the larger expected gain.
For a fixed tree and fixed bounds, the production does not appear in~\eqref{eq:closedform}: it enters the risk-neutral optimal value only through the constant term, and it affects the optimal bids only through the CVaR term.
Finnah~\cite[Prop.~2]{finnah2022optimal} obtains a related rule in a different setting, with continuous prices and bounds on the net position, so neither result subsumes the other.
There a single-crossing condition makes the bidding function, optimized for each price separately, nondecreasing; on a finite tree the ordering is imposed directly.
The type of bound determines the number of offers: under a net bound $|\gamma_m| \le u_n$ the optimal curves buy $u_n$ below a threshold and sell $u_n$ above it, in general two offers with volume $2 u_n$, while under our volume bound a single bid is optimal.

Projected onto the variables $(q_n, \gamma)$, the feasible set of~(\={P}) is the product of the hulls $T_n$, \ie, the convex hull of the product of the sets $S_n$.
A linear objective, as for $\eta = 0$, attains its maximum at a vertex of this product, a single bid at every node.
For $\eta > 0$ the objective, after eliminating $s_\ell$ and $\tau$, is concave and piecewise linear in the accepted quantities, and its maximum over the hulls $T_n$ may be attained only at points that are not vertices, which are bid curves by Proposition~\ref{prop:curves}; the difference between the optimal values of~(\={P}) and~\eqref{eq:P} is the \emph{value of bid curves} over single bids, which can be large.

\begin{example}
	\label{ex:marketmaker}
	Take $R = 1$, two equally likely children with $\pi_1 = 49$ and $\pi_2 = 51$, $\lambda_\ell = 50$ and $g_\ell = q^\da$ in both leaves, $u = 1$, and $\beta = 1/2$, so that the CVaR of the loss is the larger of the two losses.
	Up to the constant $\pi^\da q^\da$, the profits are $-\gamma_1$ and $\gamma_2$ and the objective is $(1 - \eta)(\gamma_2 - \gamma_1)/2 + \eta \min\{-\gamma_1, \gamma_2\}$.
	By Lemma~\ref{lem:segments} every single bid has $\min\{-\gamma_1, \gamma_2\} \le 0$ and $\gamma_2 - \gamma_1 \le 1$, so its objective is at most $(1 - \eta)/2$, which selling one unit at a price in $(49, 51]$ attains.
	The curve that buys and sells half a unit, both with limit price $50$, gives $\gamma = (-1/2, 1/2)$ and objective $1/2$ for every $\eta$; it is optimal, since every curve has $\gamma_2 - \gamma_1 \le 1$ (Corollary~\ref{cor:projection}), so its expected profit is at most $1/2$, and the minimum of its two profits cannot exceed that.
\end{example}

%==========================================================================
\section{Formulations}
\label{sec:formulations}
%==========================================================================

The big-M formulation we compare with is based on~\cite{stimolo2026thesis}: it keeps the bid price as a variable and models~\eqref{eq:acceptance} with one binary variable for the direction of the bid at each decision node and, for each child, one for the position of the bid price relative to the clearing price and one for acceptance.
A tolerance $\epsilon > 0$ separates the price of a rejected bid from the clearing price, so the formulation represents $S_n$ exactly when consecutive child prices differ by at least $\epsilon$; then its linear relaxation contains $\conv S_n = T_n$, and its bound is never better than that of~(\={P}).
The \emph{indicator} formulation keeps the price variable and the tolerance and writes the four cases of~\eqref{eq:acceptance} (sell or buy, accepted or rejected) with indicator constraints for each child, which the solver handles natively.
Appendix~\ref{app:formulations} writes out both formulations.

In both, a rejected sell bid has $p_n \ge \pi_m + \epsilon$ and a rejected buy bid $p_n \le \pi_m - \epsilon$.
If two consecutive child prices satisfy $\pi_{k+1} - \pi_k < \epsilon$, no bid price accepts a sell bid in the children $k + 1, \ldots, K$ only, since it would need $p_n \le \pi_{k+1}$ and $p_n \ge \pi_k + \epsilon$, and likewise no buy bid is accepted in the children $1, \ldots, k$ only.
So the price-based formulations represent $S_n$ exactly if and only if consecutive child prices differ by at least $\epsilon$ (and $\epsilon$ is at most the margin of the price bounds); otherwise they exclude the vertices $(u_n, u_n \up{k})$ and $(-u_n, -u_n \low{k})$ of these $k$, and solve a restriction of~\eqref{eq:P}.

The \emph{strengthened big-M} formulation adds the inequalities of Theorem~\ref{thm:hull} to the big-M formulation; they are valid because every feasible point of big-M is a single bid.
Lemma~\ref{lem:segments} gives instead the disjunctive formulation~\cite{balas1985disjunctive,vielma2015mixed}
\begin{equation}
	\label{eq:disjunctive}
	(q_n, \gamma) = \sum_{v \in \Vset_n} \mu_{nv} v, \qquad 0 \le \mu_{nv} \le z_{nv}, \qquad \sum_{v \in \Vset_n} z_{nv} \le 1, \qquad z_{nv} \in \{0, 1\},
\end{equation}
with $2K + 2$ binaries per decision node, no price variables, and no big-M constants.

\begin{proposition}
	\label{prop:sharp}
	Under Assumption~\ref{ass:distinct}, the points $(q_n, \gamma)$ that satisfy~\eqref{eq:disjunctive} for some $\mu$ and binary $z$ form the set $S_n$, and the points that satisfy it with $z \in [0, 1]^{2K + 2}$ form $T_n$.
\end{proposition}

\begin{proof}
	With binary $z$, at most one $\mu_{nv}$ is positive, which gives the segments of Lemma~\ref{lem:segments}.
	With $z \in [0, 1]^{2K+2}$, the constraints give $\mu \ge 0$ and $\sum_v \mu_{nv} \le \sum_v z_{nv} \le 1$, so the point is a convex combination of the points of $\Vset_n$ and of the origin, which lies in $\conv \Vset_n = T_n$; conversely every point of $T_n$ is $\sum_v \mu_{nv} v$ with $\mu \ge 0$ and $\sum_v \mu_{nv} = 1$, and $z = \mu$ is feasible.
\end{proof}

Hence the linear relaxation of~\eqref{eq:P} with~\eqref{eq:disjunctive} at every decision node has the optimal value of~(\={P}), and branch and bound has to close only the value of bid curves.

%==========================================================================
\section{Numerical Experiments}
\label{sec:experiments}
%==========================================================================

\paragraph{Data.}
We use the quarter-hourly prices of the Italian zone Centre-South (CSUD) for MI-A1, MI-A2, MI-A3, and the day-ahead market~\cite{gme_data}, and its imbalance price, computed from public data~\cite{ternaapi} as the macrozonal imbalance price plus the macrozonal non-arbitrage charge~\cite[art.~24.6.2]{arera227}.
MI-A3 trades only the quarter-hours from 12:00, so $R = 3$ in the afternoon and $R = 2$ in the morning.
The producer has 20~MW of wind and 20~MW of solar capacity in Irpinia (Campania), with production computed from hourly irradiance and wind speed at 100~m of the Open-Meteo archive~\cite{zippenfenig2024openmeteo} (ECMWF IFS, ERA5, and ERA5-Land~\cite{hersbach2020era5,munozsabater2021era5land}), a generic turbine power curve (cut-in 3, rated 12, cut-out 25~m/s), and a solar performance ratio of $0.8$.
Quantities are MW over a quarter-hour, so profits carry a factor $0.25$~h.

\paragraph{Instances.}
The test days are the 1st and the 15th of each month from January to September 2026, and 1 October 2026.
An observation consists of the deviations of the auction and imbalance prices from the day-ahead price, and of the production.
Trees are built by nested $k$-means~\cite{allawati2021two} with branching factor $b$ ($k$-means++ initialization with a fixed seed, at most 100 Lloyd iterations, empty clusters dropped).
At stage $r \le R$ the observations of a node are clustered into at most $b$ children on the deviations of MI-A$r$, and at the last stage on the standardized imbalance deviations and productions.
A child gets the cluster frequency as conditional probability and the cluster means as values; its prices are the day-ahead price of the test day plus the mean deviations.
The day-ahead position $q^\da$ of a period is the mean production of its observations, and the bid bound is $u = 0.1\, q^\da$, as in~\cite{stimolo2026thesis}, so the production also determines $u$.
A \emph{period} instance is the quarter-hour starting at the beginning of an hour, with the quarter-hours of the same hour in the 365 calendar days before the test day as observations, dropping those with a missing price (at least 1404 observations; $b \in \{3, 5\}$, 24 hours per test day).
A \emph{daily} instance contains the 96 quarter-hours of the test day, with the days among the 365 before it that have complete data and no clock change as observations (between 349 and 356), and the CVaR is taken on the daily profit ($b \in \{2, 3, 4, 5\}$).
We use $\beta = 0.95$ and $\eta \in \{0, 0.5, 0.9\}$.
Children with exactly equal prices are grouped as in \Sec\ref{sec:hull}; in the big-M and indicator formulations $\epsilon = 0.01$~EUR/MWh, the bid price lies in $[\min_i \pi_i - 1, \max_i \pi_i + 1]$~EUR/MWh, and the big-M constants are the width of this interval plus $2\epsilon$ for prices and $u_n$ for quantities.
We use Gurobi~13.0.3 on one thread, with a time limit of 600~s, a relative gap of $10^{-6}$, and default feasibility and integrality tolerances ($10^{-6}$, $10^{-5}$), on a shared Intel Xeon w9-3495X workstation.
We compare the hull LP~(\={P}), the disjunctive formulation~\eqref{eq:disjunctive}, and the big-M and indicator formulations of Appendix~\ref{app:formulations}; the strengthened big-M formulation is compared at the end of this section.
Each instance runs as one of 24 concurrent single-threaded processes, with the formulations in a fixed order, so solution times are paired.
Objective values below are certified by solving~(\={P}) and the disjunctive formulation again with gap 0, all to optimality (bound and incumbent within $2 \cdot 10^{-7}$~EUR); times and node counts come from the runs with gap $10^{-6}$.
Code and results are at \url{https://github.com/AmbrogioMB/single-bid-hull}~\cite{singlebidhull}.

For $\eta = 0$, the closed form~\eqref{eq:closedform}, the value of~(\={P}), and the certified single-bid optimum agree within $4 \cdot 10^{-15}$ relative on all 988 instances, as Theorem~\ref{thm:multistage}(b) predicts.

\begin{table}[t]
	\centering
	\caption{Instances with $\eta > 0$ (912 period, 38 daily per row); means unless stated. Curve value $V_{\mathrm{curve}} - V_{\mathrm{single}}$ in EUR cents and \% of intraday gain; LP opt.: \% with $V_{\mathrm{curve}} = V_{\mathrm{single}}$; time-outs in parentheses.}
	\label{tab:results}
	\small
	\input{table_results.tex}
\end{table}

\begin{table}[t]
	\centering
	\caption{Sensitivity to the bid bound $u$, for $b = 3$ and $\eta > 0$; means unless stated, columns as in Table~\ref{tab:results}.
		The rows with $u = 0.1\, q^\da$ are the instances with $b = 3$ of Table~\ref{tab:results}; the other rows solve only~(\={P}) and the disjunctive formulation.}
	\label{tab:sensitivity}
	\small
	\input{table_sensitivity.tex}
\end{table}

\paragraph{Value of bid curves.}
Let $V_{\mathrm{curve}}$ and $V_{\mathrm{single}}$ be the certified optimal values of~(\={P}) and~\eqref{eq:P}, and $V_{\mathrm{none}}$ the objective without intraday bids; equalities hold within $10^{-6} \max\{1, |V_{\mathrm{single}}|\}$.
For $\eta > 0$ the \emph{intraday gain} $V_{\mathrm{single}} - V_{\mathrm{none}}$, the increase of the risk-adjusted objective due to intraday trading, is positive on every instance, with means of 17.7~EUR per period and 750~EUR per day and minima of 0.51 and 320~EUR.
With $u = 0.1\, q^\da$, bid curves add on average 0.07\% of this gain for single periods, with a maximum of 7.8\%, and at most 0.016\% for days (Table~\ref{tab:results}); the relaxation~(\={P}) already attains the single-bid optimum in 60--100\% of the instances.
Table~\ref{tab:sensitivity} varies the bound for $b = 3$: as $u$ goes from $0.05\, q^\da$ to $0.5\, q^\da$, the mean value for periods goes from 0.05\% to 0.96\% of the gain and the share where~(\={P}) is exact from 86\% to 7\%; for days it is at most 0.021\%.
These values hold for one zone, one portfolio, and our choice of days, bounds, and trees, and we do not test the bids out of sample.

\paragraph{Solution times.}
With the default bid bound $u = 0.1\, q^\da$ and gap $10^{-6}$, the disjunctive formulation solves every unrounded instance, 99.4\% at the root node, in at most 2.7~s of solver time and 1.1~s of model construction; in the separate runs with the same bound and gap 0 it needs at most 2.8~s and 0.7~s, and solves 99.1\% of the instances at the root node.
The root gap $(V_{\mathrm{bigM}} - V_{\mathrm{single}}) / \max\{1, |V_{\mathrm{single}}|\}$, with $V_{\mathrm{bigM}}$ the value of the big-M relaxation, is 0.46\% for periods and 0.93\% for days on average (maxima 132\% and 58\%).
On the 114 daily instances with $b \ge 3$ and $\eta > 0$, big-M reaches the time limit on 59 and indicators on 2; on all daily instances with $\eta > 0$, the median ratio to the disjunctive solver time is 67 for indicators (all runs) and 86 for big-M (runs reported optimal).

\paragraph{Small price gaps and rounded prices.}
Distinct child prices closer than $\epsilon$ occur on 162 of the 228 daily and 12 of the 2736 period instances, built on 54 of the 76 daily and 4 of the 912 period trees; a gap within $10^{-9}$ of $\epsilon$, the floating-point roundoff of one cent, counts as $\epsilon$.
On these instances the price-based formulations solve a restriction of~\eqref{eq:P} (\Sec\ref{sec:formulations}).
Only 10 of the 114 larger daily instances have all gaps at least $\epsilon$; on them big-M reaches the time limit once, and on the daily instances with $\eta > 0$ and all gaps at least $\epsilon$ the median ratios to the disjunctive solver time are 24 for indicators and 28 for big-M.
To compare the formulations on the same feasible sets on all instances, we also round every price of the trees to the market tick of 0.01~EUR/MWh, so that distinct child prices differ by at least $\epsilon$ and all formulations represent the same single bids.
On the 114 daily instances with $b \ge 3$ and $\eta > 0$, big-M then reaches the time limit on 67 and indicators on 1; on all daily instances with $\eta > 0$, the median ratio is 73 for indicators (all runs) and 70 for big-M (runs reported optimal), and the disjunctive formulation needs at most 3.1~s.
With rounded prices and gap $10^{-6}$, the value of bid curves is 0.065\% of the intraday gain on average for periods and at most 0.016\% for days.

\paragraph{Accuracy of the price-based formulations.}
Relative differences are divided by $\max\{1, |V_{\mathrm{single}}|\}$.
In runs reported optimal, the big-M and indicator formulations never exceed the certified optimum by more than $10^{-6}$, and fall below it by more than $10^{-6}$ in 54 indicator runs (at most $2.55 \cdot 10^{-4}$) and 37 big-M runs (at most $1.11 \cdot 10^{-4}$); time-limited big-M incumbents are up to $3.84 \cdot 10^{-4}$ below.
Of these shortfalls, 46 and 24 are on instances with small price gaps, where~\eqref{eq:P} may have bids that these formulations exclude.
The others occur on 17 instances, which we solve again with gap 0, feasibility and integrality tolerances $10^{-9}$, and NumericFocus 3.
The disjunctive formulation again attains the certified optimum on all of them, and the shortfalls disappear except in three runs: one of big-M (relative shortfall $4.1 \cdot 10^{-6}$) and two of indicators ($4.8 \cdot 10^{-6}$ and $1.0 \cdot 10^{-4}$).
In each of the three, the disjunctive optimum buys $u_n$ in all children of one node, while the solution reported optimal rejects the bid in the child with the highest price.
Fixing the accepted quantities of the disjunctive optimum in the price-based formulation gives a feasible solution with a better objective than the reported optimum, so these shortfalls come from the tolerances of the solver, not from the formulation.
With rounded prices, compared with the disjunctive objective of the same run, runs reported optimal never exceed it by more than $10^{-6}$, and fall below it by more than $10^{-6}$ in 37 indicator runs (at most $6.4 \cdot 10^{-5}$) and 34 big-M runs (at most $1.2 \cdot 10^{-4}$); we did not diagnose these.
The repository contains the per-instance results, the diagnostic runs, and the script that checks the three fixed solutions.

\paragraph{Strengthened big-M.}
On the rounded-price daily instances with $\eta > 0$, the same paired runs also solve the strengthened big-M formulation.
Its relaxation attains the bound of~(\={P}), and it solves every instance, 94\% at the root node, in at most 21.6~s, while big-M alone reaches the time limit on 67 of the 114 instances with $b \ge 3$.
Six strengthened big-M runs fall below the disjunctive objective by more than $10^{-6}$ relative.
The largest relative shortfall is about $7.3 \cdot 10^{-6}$.
The strengthened formulation remains slower than the disjunctive one by a median factor of 6: the hull inequalities remove much of the difficulty of big-M, and the disjunctive formulation is faster still with the same bound.

%==========================================================================
\section{Conclusions}
\label{sec:conclusions}
%==========================================================================

We described the convex hull of single price-quantity bids at a node of a scenario tree: $K + 3$ inequalities, all facets, whose $2K + 2$ vertices are the bids of maximum size.
Its projection onto the accepted quantities is the set of outcomes of bid curves whose total volume is at most the bound on a single bid, so the relaxation obtained from the node-wise hulls is a bid-curve problem.
For a risk-neutral producer this relaxation is exact and has a closed form: an optimal bid sells or buys the full bound in the children beyond a price threshold.
With a CVaR term, the gap of the relaxation is the value of bid curves over single bids, which can be large (Example~\ref{ex:marketmaker}).
The hull also gives a disjunctive formulation whose linear relaxation is this bid-curve problem.

With the default bid bound of $0.1\, q^\da$, curves add 0.07\% of the intraday gain on average for single quarter-hours, with a maximum of 7.8\%.
Across all tested bid bounds, the gain from curves reaches 10.94\% of the intraday gain for a single quarter-hour and stays below 0.021\% for days.
The disjunctive formulation solves every daily instance in seconds.
On the 114 larger risk-averse daily instances, big-M reaches the ten-minute limit 59 times and indicators twice.
With prices rounded to the market tick, all formulations represent the same bids, and big-M reaches the limit 67 times and indicators once.
With the hull inequalities, big-M no longer reaches the time limit, but it remains slower than the disjunctive formulation by a median factor of 6.

Three questions remain open.
The first is a bound that couples the nodes, such as a limit on the cumulative position over the auctions.
The feasible set is then no longer a product of node sets, and the intersection of the node-wise hulls with the coupling constraints may be strictly larger than the convex hull.
The second is asymmetric imbalance prices, with different prices for long and short positions.
If the price paid for a shortfall is at least the price received for a surplus in each scenario, the profit in each scenario is concave in the final position.
Even under this price ordering, the risk-neutral exactness result in Theorem~\ref{thm:multistage}(b) can fail.
The third is the out-of-sample performance.
Our experiments measure the optimization problem on historical trees, and whether bid curves improve the realized profit depends on how the trees are built and updated.

\section*{Acknowledgments}

We thank Silvia Maria Teresa Stimolo for the preliminary computational tests in her master's thesis~\cite{stimolo2026thesis}.

\bibliography{references}

\appendix

%==========================================================================
\section{Price-based formulations}
\label{app:formulations}
%==========================================================================

We write the two formulations for one decision node $n$ and one period, with bound $u = u_n$ and children $m \in \Cset(n)$ with prices $\pi_m$; in the experiments they are repeated for every decision node and period.
Both keep the bid quantity $q \in [-u, u]$ and the bid price $p \in [\underline{p}, \overline{p}]$ as variables, with $\underline{p} = \min_m \pi_m - 1$ and $\overline{p} = \max_m \pi_m + 1$, and a binary variable $y$ equal to 1 for a sell bid.
In both, children with exactly equal prices get equal accepted quantities, and the tolerance is $\epsilon = 0.01$.

\paragraph{Big-M.}
With $M = \overline{p} - \underline{p} + 2\epsilon$, the direction constraints are $q \le u y$ and $q \ge -u (1 - y)$.
Each child $m$ has a binary variable $z_m$, equal to 1 if $p \le \pi_m$ and to 0 if $p \ge \pi_m$, and a binary variable $w_m$, equal to 1 if the bid is accepted in $m$, with the constraints
\begin{equation*}
	\begin{array}{ll}
		p \le \pi_m + M (1 - z_m), & p \ge \pi_m - M z_m,\\
		y + z_m \ge 1 - w_m, & y + z_m \le 1 + w_m,\\
		y - z_m \le 1 - w_m, & z_m - y \le 1 - w_m,\\
		-u w_m \le \gamma_m \le u w_m, & q - u (1 - w_m) \le \gamma_m \le q + u (1 - w_m),\\
		p \ge \pi_m + \epsilon - M (w_m - y + 1), & p \le \pi_m - \epsilon + M (w_m + y).
	\end{array}
\end{equation*}
The first row places $p$ on one side of $\pi_m$.
The second and third give $w_m = 1$ exactly when $y = z_m$, \ie, for a sell bid with $p \le \pi_m$ or a buy bid with $p \ge \pi_m$.
The fourth gives $\gamma_m = q$ if the bid is accepted and $\gamma_m = 0$ otherwise.
The last row requires $p \ge \pi_m + \epsilon$ for a rejected sell bid ($w_m = 0$, $y = 1$) and $p \le \pi_m - \epsilon$ for a rejected buy bid ($w_m = 0$, $y = 0$), and is inactive otherwise.
The formulation has $1 + 2K$ binary variables per decision node, where $K$ is the number of children.

\paragraph{Indicators.}
The direction is given by the indicator constraints $y = 1 \Rightarrow q \ge 0$ and $y = 0 \Rightarrow q \le 0$.
Each child $m$ has four binary variables $s^\mathrm{a}_m$, $s^\mathrm{r}_m$, $b^\mathrm{a}_m$, $b^\mathrm{r}_m$ for the cases sell accepted, sell rejected, buy accepted, and buy rejected, with $s^\mathrm{a}_m + s^\mathrm{r}_m = y$ and $b^\mathrm{a}_m + b^\mathrm{r}_m = 1 - y$, and the indicator constraints
\begin{gather*}
	s^\mathrm{a}_m = 1 \Rightarrow p \le \pi_m, \qquad
	s^\mathrm{r}_m = 1 \Rightarrow p \ge \pi_m + \epsilon,\\
	b^\mathrm{a}_m = 1 \Rightarrow p \ge \pi_m, \qquad
	b^\mathrm{r}_m = 1 \Rightarrow p \le \pi_m - \epsilon.
\end{gather*}
A binary variable $a_m = s^\mathrm{a}_m + b^\mathrm{a}_m$ marks acceptance, with $a_m = 1 \Rightarrow \gamma_m = q$ and $a_m = 0 \Rightarrow \gamma_m = 0$.
The formulation has $1 + 5K$ binary variables per decision node.

\end{document}

%% file: definitions.tex
\newcommand{\ie}{{\it i.e.}}

\newcommand{\ones}{\mathbf 1}
\newcommand{\reals}{{\mathbf R}}

\newcommand{\Expect}{\mathop{\bf E{}}}

\newcommand{\Sec}{Section\;}

\newtheorem{theorem}{Theorem}[section]  % Restart counter every section
\newtheorem{lemma}[theorem]{Lemma}  % All environments share one counter
\newtheorem{corollary}[theorem]{Corollary}
\newtheorem{proposition}[theorem]{Proposition}
\newtheorem{assumption}[theorem]{Assumption}

\theoremstyle{definition}

\theoremstyle{remark}
\newtheorem{example}[theorem]{Example}

\newtheorem{remark}[theorem]{Remark}

\newcommand{\conv}{\mathop{\bf conv}}

%% file: table_results.tex
% Generated by code/make_table.py from code/results_v5, results_v3_diag (and results_v2, results_v3_tight for the bid bounds). Do not edit.
\begin{tabular}{lrrrrrrrrrr}
\toprule
& & & \multicolumn{3}{c}{Curve value} & LP opt. & Root gap & \multicolumn{3}{c}{Time (s)}\\
\cmidrule(lr){4-6} \cmidrule(lr){9-11}
Inst. & $b$ & Leaves & cent & \% mean & \% max & (\%) & big-M (\%) & disj. & indic. & big-M\\
\midrule
Period & 3 & 53 & 1.85 & 0.0954 & 7.832 & 72 & 0.39 & $<$0.01 & 0.02 (0) & 0.02 (0)\\
Period & 5 & 273 & 0.61 & 0.0349 & 2.726 & 60 & 0.52 & 0.01 & 0.09 (0) & 0.20 (0)\\
Day & 2 & 15 & 0.06 & 0.0001 & 0.002 & 100 & 0.08 & 0.03 & 0.71 (0) & 1.17 (0)\\
Day & 3 & 67 & 0.33 & 0.0006 & 0.006 & 89 & 0.39 & 0.18 & 9.21 (0) & 150 (4)\\
Day & 4 & 140 & 0.61 & 0.0008 & 0.008 & 76 & 2.01 & 0.46 & 43 (0) & 418 (20)\\
Day & 5 & 235 & 1.43 & 0.0014 & 0.016 & 68 & 1.22 & 1.12 & 247 (2) & 575 (35)\\
\bottomrule
\end{tabular}

%% file: table_sensitivity.tex
% Generated by code/make_table.py from code/results_v5, results_v3_diag (and results_v2, results_v3_tight for the bid bounds). Do not edit.
\begin{tabular}{lrrrrrr}
\toprule
& & & \multicolumn{3}{c}{Curve value} & LP opt.\\
\cmidrule(lr){4-6}
Inst. & $u / q^\da$ & Instances & cent & \% mean & \% max & (\%)\\
\midrule
Period & 0.05 & 912 & 0.43 & 0.0510 & 10.940 & 86\\
Period & 0.1 & 912 & 1.85 & 0.0954 & 7.832 & 72\\
Period & 0.2 & 912 & 6.97 & 0.2594 & 8.215 & 46\\
Period & 0.5 & 912 & 31.90 & 0.9598 & 10.394 & 7\\
Day & 0.05 & 38 & 0.16 & 0.0004 & 0.005 & 92\\
Day & 0.1 & 38 & 0.33 & 0.0006 & 0.006 & 89\\
Day & 0.2 & 38 & 1.05 & 0.0008 & 0.004 & 66\\
Day & 0.5 & 38 & 9.72 & 0.0038 & 0.020 & 29\\
\bottomrule
\end{tabular}